\documentclass[a4paper,12pt]{amsart}

\usepackage{amsmath}
\usepackage{amssymb}
\usepackage{mathrsfs}
\usepackage{ifthen}
\usepackage{graphicx}
\usepackage{mathtools}
\usepackage[T1]{fontenc} 
\usepackage{bbm}

\def\switchlinenumbers{\@ifstar
	{\let\makeLineNumberOdd\makeLineNumberRight
		\let\makeLineNumberEven\makeLineNumberLeft}%
	{\let\makeLineNumberOdd\makeLineNumberLeft
		\let\makeLineNumberEven\makeLineNumberRight}%
}

\def\setmakelinenumbers#1{\@ifstar
	{\let\makeLineNumberRunning#1%
		\let\makeLineNumberOdd#1%
		\let\makeLineNumberEven#1}%
	{\ifx\c@linenumber\c@runninglinenumber
		\let\makeLineNumberRunning#1%
		\else
		\let\makeLineNumberOdd#1%
		\let\makeLineNumberEven#1%
		\fi}%
}

\nonstopmode \numberwithin{equation}{section}
\newtheorem*{theorem*}{Theorem}

\newtheorem{thm}{Theorem}[section]
\newtheorem{cor}[equation]{Corollary}
\newtheorem{lem}[equation]{Lemma}

\theoremstyle{definition}
\newtheorem{defn}{Definition}[section]

\newtheorem{prob}[equation]{Problem}
\newtheorem{rem}{Remark}[section]

\newcounter{minutes}
\divide\time by 60
\newcounter{hours}
\multiply\time by 60
\addtocounter{minutes}{-\time}

\newcounter {own}
\def\theown {\thesection       .\arabic{own}}

\newenvironment{pf}[1][]{%
	\vskip 3mm
	\noindent
	\ifthenelse{\equal{#1}{}}%
	{{\slshape Proof. }}%
	{{\slshape #1.} }%
}%
{\qed\bigskip}

\newcounter{alphabet}

\def\be{\begin{equation}}
	\def\ee{\end{equation}}

\newcommand{\bee}{\begin{enumerate}}
	\newcommand{\eee}{\end{enumerate}}

\newcommand{\blem}{\begin{lem}}
	\newcommand{\elem}{\end{lem}}
\newcommand{\bthm}{\begin{thm}}
	\newcommand{\ethm}{\end{thm}}
\newcommand{\bcor}{\begin{cor}}
	\newcommand{\ecor}{\end{cor}}
\newcommand{\beg}{\begin{examp}}
	\newcommand{\eeg}{\end{examp}}
\newcommand{\begs}{\begin{examples}}
	\newcommand{\eegs}{\end{examples}}
\newcommand{\bdefe}{\begin{defin}}
	\newcommand{\edefe}{\end{defin}}
\newcommand{\bprob}{\begin{prob}}
	\newcommand{\eprob}{\end{prob}}
\newcommand{\bei}{\begin{itemize}}
	\newcommand{\eei}{\end{itemize}}

\newcommand{\norm}[1]{\left\lVert#1\right\rVert}

\newcommand{\innpdct}[1]{\left\langle#1\right\rangle}

\begin{document}
	
	\title{Bohr radius for Schur-Agler Class}

	\author{Vasudevarao Allu}
	\address{Vasudevarao Allu,
		Department of Mathematics,
		School of Basic Sciences,
		Indian Institute of Technology Bhubaneswar,
		Jatni 752050, Odisha, India.}
	\email{avrao@iitbbs.ac.in}
	
	\author{Ramesh Manna}
	\address{Ramesh Manna,
		School of Mathematical Sciences,
		National Institute of Science Education and Research,
		Bhubaneswar, India.}
	\address{Homi Bhabha National Institute, Training School Complex, Anushakti Nagar, Mumbai 400094, India}
	
	\email{rameshmanna@niser.ac.in}
	
	\author{Subhadip Pal}
	\address{Subhadip Pal,
		Department of Mathematics,
		Indian Institute of Technology Kanpur,
		Kalyanpur, Kanpur, Uttar Pradesh 208016,
		India.}
	\email{subhadippal33@gmail.com}

	\subjclass[{AMS} Subject Classification:]{Primary 47A48, 47A13, 32A10, 32A38; Secondary 32A35}
	
	\def\thefootnote{}
	\footnotetext{ {\tiny File:~\jobname.tex,
			printed: \number\year-\number\month-\number\day,
			\thehours.\ifnum\theminutes<10{0}\fi\theminutes }
	} \makeatletter\def\thefootnote{\@arabic\c@footnote}\makeatother

	\begin{abstract}
	In this paper, we investigate two radii associated with bounded holomorphic functions on the unit polydisk $\mathbb{D}^d=\{z=(z_1,\dots,z_d)\in\mathbb{C}^d: |z_1|,\dots,|z_d|<1\}$. More precisely, we study the relationship between the well-known Bohr radius and the Bohr-Agler radius, which was recently introduced by G. Knese [{\it Proc. Amer. Math. Soc., Ser. B }12 (2025), 48--63] for Schur-Agler class on the polydisk $\mathbb{D}^d$. We prove explicit upper and lower bound for the Bohr-Agler radius in more general form. As a consequence of our main result, we show that new bound of Bohr-Agler radius improves the earlier known lower bound of Bohr radius. Further, we establish an upper estimate for Dixon's constant in the context of Agler norm of homogeneous polynomials. Inspired by G. Knese, our proof uses operator-theoretic realizations with coefficient estimates. By expressing the transfer-function realization formula through a word expansion, we obtain full control of the coefficients to determine the $p$-Bohr–Agler radius. In the final section, we study the $p$-Bohr radius of bidisk and the annulus.
	\end{abstract}

	\maketitle
	\pagestyle{myheadings}
	\markboth{Vasudevarao Allu, Ramesh Manna and Subhadip Pal}{Bohr radius for Schur-Agler Class}
	
	\section{Introduction}
	 In the early twentieth century, while investigating the absolute convergence of ordinary Dirichlet series, the Bohr radius was introduced by Harald Bohr. The Bohr radius provides a measure of absolute convergence of power series of bounded holomorphic function.	Let $\mathcal{S}_{d}$ denote the {\it Schur class} of the unit polydisk $\mathbb{D}^d$ and it consists of all holomorphic functions $f: \mathbb{D}^d \rightarrow \overline{\mathbb{D}}$. For $1\leq p<\infty$ and $f\in \mathcal{S}_d$ with the power series expansion $f(z)=\sum_{\alpha}c_{\alpha} z^{\alpha}$, we write the coefficient-wise $\ell_p$-norm as
	\begin{equation*}
		\norm{f}_{p}:=\left(\sum_{\alpha}|c_{\alpha}|^{p}\right)^{1/p}.
	\end{equation*}
Let $f_{r}(z)=f(rz)$ for $0<r<1$. Then, we define 
\begin{equation*}
	\norm{f}_{p,r}:=\left(\sum_{\alpha}|c_{\alpha}|^{p}r^{p|\alpha|}\right)^{1/p}.
\end{equation*}
	\begin{defn}
	Let $1\leq p<\infty$. We define the $p$-Bohr radius of the Schur class $\mathcal{S}_d$ is defined by
	\begin{equation*}
		K_{p}(\mathcal{S}_{d}):=\sup\left\{r>0: \,\,		\norm{f}_{p,r}=\left(\sum_{\alpha}|c_{\alpha}|^{p}r^{p|\alpha|}\right)^{1/p}\leq 1 \,\,\mbox{for all}\, f\in \mathcal{S}_{d} \right\}.
	\end{equation*}
	\end{defn}
	For $p=1$, the classical Bohr radius $K_{1}(\mathcal{S}_{d}):=K_{d}$ has been extensively studied in last few decades. The only exact value of the Bohr radius is $K_{1}=1/3$, which was proved by Harald Bohr \cite{Bohr-1914}. In 1997, Boas and Khavinson \cite{boas-1997} obtained the following estimate:
	\begin{equation*}
		\frac{1}{3\sqrt{d}}<K_{d}<2\sqrt{\frac{\log d}{d}}.
	\end{equation*}
	The paper of Boas and Khavinson \cite{boas-1997} has served as a source of inspiration for numerous subsequent works, establishing connections between the asymptotic behavior of $K_d$ and various problems in functional analysis, including the geometry of Banach spaces and the unconditional basis constants of spaces of polynomials. We refer to \cite{Defant-Prengel-2006} for a survey of some of these developments. Consequently, considerable attention has been devoted in recent years (see \cite{bayart-advance-2014,defant-2006,defant-2011}) to determining the asymptotic behavior of $K_d$ as 
	\begin{equation*}
		K_{d} \sim \sqrt{\frac{\log d}{d}}. 
	\end{equation*}
	Therefore, determining the exact value of $K_d$ for $d>1$ remains an open problem. Recently, there has been an interesting progress in this problem determining the Bohr radius $K_2$ for bidisk $\mathbb{D}^2$. From the Boas and Khavinson estimates, it was known to us that $K_{2}\geq 0.287347$. G. Knese \cite{knese-PAMS-2025} has improved the lower bound for $K_2$ to $0.3006$. Further, a recent result of Baran {\it et. al} \cite{Baran-Wojtylak-JFA-2026} shows that $K_2\leq 0.3177$ which is an improvement to the known upper bound for $K_2$. In \cite{Baran-Wojtylak-JFA-2026}, the authors have developed a contractive realization theory for the annulus and related intersections of disks, which leads to new coefficient estimates and, in particular, new bounds for the Bohr radius of the bidisk and the annulus.
	
	For $p\geq 1$, the $p$-Bohr radius $K_p(\mathcal{S}_d)$ was introduced and extensively studied by Djakov and Ramanujan \cite{Djakov & Ramanujan & J. Anal & 2000}. Using the Hausdorff-Young inequality, one can easily observe that $K_{p}(S_{1})=1$ for $p\geq 2$. However, determining the precise value of $K_{p}(S_{1})$ for $1<p<2$ appears to be rather challenging. For $p\in (1,2)$, the best known estimates obtained in \cite[Theorem 8]{Djakov & Ramanujan & J. Anal & 2000} are given by
	\begin{equation}\label{AMP-P1-e-012}
\delta_{p}:=\frac{p}{\left(2^{\frac{1}{2-p}}+p^{\frac{1}{2-p}}\right)^{2-p}}\left(\frac{1}{d}\right)^{\frac{2-p}{2p}}\leq K_p(\mathcal{S}_d)<C_{p} \left(\frac{\log d}{d}\right)^{\frac{2-p}{p}},
	\end{equation}
	where $C_p$ is a constant. For more aysmptotic results and generalizations on $p$-Bohr radius we refer to \cite{Subhadip-Vasu-P4-forum,Subhadip-Vasu-P5,Blasco-Collect-2017,das-2023,Das-2024-forum}.
	
	Next, we concentrate on an interesting subclass of Schur class, namely {\it Schur-Agler class}. The Schur-Agler class $\mathcal{A}_d$ of unit polydisk $\mathbb{D}^d$ is the set of all functions $f\in \mathcal{S}_{d}$ satisfying $\norm{f(T_{1},\ldots, T_{d})}\leq 1$ for all $d$-tuples $T=(T_1, \ldots, T_d)$ of commuting strictly contractive operators on a Hilbert space $\mathcal{H}$. The class is named after J. Agler, who introduced and developed the foundational theory of the Schur--Agler class (see \cite{agler-OTAA-1990}). It is worth noting that $\mathcal{S}_1=\mathcal{A}_1$ by von Neumann's inequality \cite{von-Neumann-1951}, while And\^{o}'s inequality \cite{Ando-1963} yields $\mathcal{S}_2=\mathcal{A}_2$. On the other hand, counterexamples constructed by Varopoulos \cite{Varopoulos-1974} show that $\mathcal{S}_d\neq\mathcal{A}_d$ for $d>2$. For more intriguing aspects of Schur-Agler class we refer to \cite{Anderson-Dritschel-Rovnyak-2008,Debnath-Sarkar-2021,Kojin-2024}.
	
	 Motivated by the work of Knese \cite{knese-PAMS-2025}, we can consider the $p$-Bohr radius for Schur-Agler class $\mathcal{A}_d$. 

	\begin{defn}
		Let $1\leq p<\infty$. We define the $p$-Bohr radius of the Agler class, which we will call as $p$-Bohr-Agler radius:
		\begin{equation*}
			K_{p}(\mathcal{A}_{d}):=\sup \left\{r>0: \norm{f}_{p,r}=\left(\sum_{\alpha}|c_{\alpha}|^{p}r^{p|\alpha|}\right)^{1/p}\leq 1\quad \mbox{for all}\,\, f\in \mathcal{A}_{d}\right\}.
		\end{equation*}
	\end{defn}
	Evidently, for any $p\geq 1$, we have $K_p(\mathcal{A}_d)\geq K_p(\mathcal{S}_d)$. Further, from the above discussion, $K_p(\mathcal{A}_{1})=K_p)(\mathcal{S}_{1})$ and $K_p(\mathcal{A}_2)=K_p(\mathcal{S}_2)$. The main aim of this paper is to obtain estimates for $K_p(\mathcal{A}_d)$ as well as its correct asymptotic behavior. 
	
	\section{Main Results}
	The first main result of our paper gives an improved explicit lower estimate for $K_p(\mathcal{A}_d)$.
	\begin{thm}\label{AMP-P1-thm-01}
		For any $1\leq p<\infty$ and $d\geq 1$, we have
		\begin{equation*}
			K_{p}(\mathcal{A}_{d})\geq r^*,
		\end{equation*}
	where $r^*$ is the positive root of the equation 
	\begin{equation*}
		\sum_{m=1}^{\infty}r^{pm}\,\left\{\binom{d+m-2}{m-1}\right\}^{p/2}=\inf_{x\in (0,1)}\frac{1-x^p}{(1-x^2)^p}.
	\end{equation*}
	\end{thm}

\begin{rem}\label{AMP-P1-rem-01}
	\begin{enumerate}
		\item If $f_{1}$ and $f_{2}$ are two nonnegative functions with real variables then $\inf(f_1 \cdot f_2)\geq (\inf f_1)\cdot (\inf f_2)$.
		\item It is worth noting that
		\begin{align*}
			\inf_{x\in (0,1)}\frac{1-x^p}{(1-x^2)^p} &=\inf_{x\in (0,1)}\frac{1-x^p}{1-x^2}\cdot \frac{1}{(1-x^2)^{p-1}}\\ &
			\geq \left(\inf_{x\in (0,1)} \frac{1-x^p}{1-x^2}\right)\left(\inf_{x\in (0,1)}\frac{1}{(1-x^2)^{p-1}}\right)\\ &> \inf_{x\in (0,1)}\frac{1-x^p}{1-x^2}=\frac{p}{2}
		\end{align*}
		holds for any $p\in (1, 2)$.
	\end{enumerate}
\end{rem}
In view of the above Remark \ref{AMP-P1-rem-01} and observing the proof of \eqref{AMP-P1-e-012} in \cite{Djakov & Ramanujan & J. Anal & 2000}, we have the following immediate consequence.
\begin{cor}
	For $p\in (1,2)$, $K_p(\mathcal{A}_2)=K_p(\mathcal{S}_2)\geq r^*$ and $r^*> \delta_p$, where $r^*$ is the constant as defined in Theorem \ref{AMP-P1-thm-01}.
\end{cor}

We obtain an upper bound for $K_{p}(\mathcal{A}_d)$ by employing a construction of Maurizi and Queff\'{e}lec \cite{Maurizi-Queffelec-2010}, originally introduced to establish the optimality of the exponents in the celebrated Bohnenblust-Hille inequalities \cite{Bohnenblust-Hille-1931}. A key advantage of their construction in our setting is that the functions involved belong to the Schur-Agler class, allowing us to apply these examples directly to derive the desired upper bound.
\begin{thm}\label{AMP-P1-thm-02} 
	Let $1\leq p<\infty$. For any positive integers $q,m$ we have
	\begin{equation}\label{AMP-P1-e-006-a}
		q^{\frac{1}{2m}-\frac{2-p}{2p}}\geq K_{p}(\mathcal{A}_{qm}).
	\end{equation} 
	Further, for $p\in (1,2)$
	\begin{equation*}
		K_{p}(\mathcal{A}_d)\sim \left(\frac{\log d}{d}\right)^{\frac{2-p}{2p}}.
	\end{equation*}
\end{thm}

There is another interesting study of useful inequalities comparing the Schur norm 
\begin{equation*}
	\norm{f}_{\infty}=\sup \{|f(z)|: z\in \mathbb{D}^d\}
\end{equation*}
and the Agler norm
\begin{equation*}
	\norm{f}_{A}=\sup\{\norm{f(T)}\}
\end{equation*}
where supremum is taken over all $d$-tuples $T$ of commuting strictly contractive operators on some Hilbert space $H$. Defining the constant
\begin{equation*}
	C_m(d)=\sup \left\{\frac{\norm{Q}_{A}}{\norm{Q}_{\infty}}: Q\in \mathbb{C}[z_1,\ldots, z_d] \,\, \mbox{homogeneous and }\,\, \mbox{deg}\,Q=m\right\}
\end{equation*}
Knese \cite{knese-PAMS-2025} has given an improved bound of $C_m(d)$ to prove a lower bound Schur-Agler radius. Using the Bohnenblust-Hille type inequalities from \cite{Dimant-2016} and the polarization inequality from \cite{Sarantopoulos-1986}, we obtain Dixon's bound for the unit ball in 
\begin{equation*}
	\ell^d_p=\left\{z=(z_1,\ldots,z_d)\in \mathbb{C}^d: \left(\sum_{j=1}^{d}|z_j|^p\right)^{1/p}<1\right\},
\end{equation*}
where $1\leq p<\infty$. For any $1\leq p<\infty$, we define
\begin{equation*}
	C_{m,p}(d)=\sup \left\{\frac{\norm{Q}_{A}}{\norm{Q}_{p}}: Q\in \mathbb{C}[z_1,\ldots, z_d] \,\, \mbox{homogeneous and }\,\, \mbox{deg}\,Q=m\right\},
\end{equation*}
where 
\begin{equation*}
	\norm{Q}_p:=\sup_{z\in B_{\ell^d_p}}|Q(z)|.
\end{equation*}
The following result gives an upper estimate for the Dixon's constant $C_{m,p}(d)$.
\begin{thm}\label{AMP-P1-thm-03}
	There exists a constant $c$ such that for $1\leq p<\infty$ and $m,d\geq 2$ we have 
	\begin{align*}
		C_{m,p}(d) \leq 
		\begin{cases} 
			c \,d^{\frac{(m-1)^2}{p}}\left(\frac{m^{m/p'}}{m!}\right) & \text{if }\, \,( m-1)\leq p\leq 2(m-1) \\[4mm] 
			c \,d^{\frac{(m-1)(p+2)-p}{2p}}\left(\frac{m^{m/p'}}{m!}\right) & \text{if }\,\, p>2(m-1),
		\end{cases}
	\end{align*}
	where $p'$ is the conjugate exponent of $p$.
\end{thm}

In the following three sections, we present the proofs of our main results, together with the necessary discussion.
\section{Lower bound for $p$-Bohr-Agler radius: Theorem \ref{AMP-P1-thm-01}}

In view of the result of Agler and McCarthy \cite{agler-McCarthy-1999,agler-McCarthy-interpolation-book}, every function $f\in \mathcal{A}_{d}$  possess an isometric transfer function realization:
\begin{equation}\label{AMP-P1-e-001}
	f(z)=A+BQ(z)(I-DQ(z))^{-1}C, 
\end{equation} 
	where 
	$$
		M=
		\begin{bmatrix}
			A & B \\
			C & D
		\end{bmatrix}
	$$
is a block isometric operator on $\mathbb{C}\oplus \mathcal{H}$. Note that $\mathcal{H}$ is a Hilbert space with a orthogonal decomposition 
\begin{equation*}
	\mathcal{H}=\mathcal{H}_{1}\oplus\cdots \oplus\mathcal{H}_{d}.
\end{equation*}
Further, $Q(z)=\sum_{j=1}^{d}z_{j}Q_{j}$, where $Q_{j}$ is projection onto the Hilbert space $\mathcal{H}_{j}$. It is worth noting that $M$ is a contraction, and hence we have
\begin{equation*}
	\norm{B}^{2},\, \norm{C}^{2}\leq (1-\norm{A}^2). 
\end{equation*}
In particular, we obtain $A=c_{0}$ and
\begin{equation}
	\norm{B}\norm{C}\leq (1-|c_{0}|^2).
\end{equation}
We want to write the power series expansion for $f$ in terms of the above realization formula. Before this we need to understand the following ``word'' notation from \cite{knese-PAMS-2025}. Let $[m]=\{1,\ldots, d\}$. Let
\begin{equation*}
	W(m,d):=\{w:[m]\rightarrow [d]\}
\end{equation*}
be the set of functions from $[m]$ to $[d]$. In another way, $W(m,d)$ is the set of ``words'' of length $m$ with $d$ letters. For each $w\in W(m,d)$, we use the notation $w=(w(1), \ldots, w(m))$, where $w(j)\in \{1,\ldots,d\}$ for each $j \in \{1,\ldots,m\}$. Define 
\begin{equation*}
	\alpha(w)=\left(\#\{j:w(j)=1\}, \ldots, \# \{j:w(j)=d\}\right)\in \mathbb{N}^{d}
\end{equation*}
for $w\in W(m,d)$. For example, the word $w\in W(4,3)$ with $w=(3121)$ has $\alpha(w)=(2,1,1).$
By expanding the transfer function realization \eqref{AMP-P1-e-001} for $f(z)=\sum_{\alpha}c_{\alpha}z^{\alpha}$, we obtain the $k$-th homogeneous term as 
\begin{equation}\label{AMP-P1-e-002}
	BP(z)(DP(z))^{k-1}C,
\end{equation}
where $k\geq 1$. For any fixed $k\geq 1$, we have
\begin{align*}
	BQ(z)(DQ(z))^{k-1}C &= B\left(\sum_{j_{1}}^{d}z_{j_{1}}Q_{j_1}\right)D\left(\sum_{j_{2}}^{d}z_{j_{2}}Q_{j_2}\right)D\cdots D \left(\sum_{j_{k}}^{d}z_{j_{k}}Q_{j_k}\right)C\\[2mm] & = B Q_{w(1)}D \cdots D Q_{w(k)} C z_{w(1)}z_{w(2)}\cdots z_{w(k)}.
\end{align*}
 Expanding \eqref{AMP-P1-e-002} we obtain the coefficient formulas for $f$ as 
\begin{equation*}
	c_{\alpha}= \sum_{\substack{w\in W(m,d)\\ \alpha(w)=\alpha}} B Q_{w(1)}D\cdots D Q_{w(k)}C.
\end{equation*}
To prove our main result, the main quantity we want to estimate
\begin{equation}\label{AMP-P1-e-003}
		S_{m,p}:= \sum_{\alpha: |\alpha|=m} |c_{\alpha}|^{p}
\end{equation}
for any $p\geq 1$.
\begin{lem}
	Let $f:\mathbb{D}^{d}\rightarrow \overline{\mathbb{D}}$ be holomorphic function with the power series expansion $f(z)=\sum_{\alpha}c_{\alpha}z^{\alpha}$. For any $1\leq p<\infty$ and $m\geq 1$, we have
	\begin{equation*}
		S_{m,p}\leq \left(1-|c_{0}|^2\right)^{p} \left\{\binom{d+m-2}{k-1}\right\}^{p/2},
	\end{equation*} 
where $S_{m,p}$ is given by \eqref{AMP-P1-e-003}.
\end{lem}
\begin{pf}
	Let $\gamma_{\alpha}=\overline{\text{sgn}\, c_{\alpha}}$ for any multi-index $\alpha$, which yields $\gamma_{\alpha}c_{\alpha}=|c_{\alpha}|$. 
	We want to prove the inequality for $m=1$. By using the Schwarz lemma for the polydisk one can derive the inequality for $m=1$. It will be very interesting if we give an alternative proof using the transfer function realization formula. Let $e_{1}, e_{2}, \ldots, e_{d}$ be the standard basis of vectors of $\mathbb{N}^{d}$ or $\mathbb{C}^d$. We obtain 
	\begin{equation*}
		S_{1,p} = \sum_{k=1}^{d} \gamma^{p}_{e_{k}}c^p_{e_k}= \sum_{k=1}^{d}\gamma^{p}_{e_{k}} (BQ_{k}C)^p=B^{p}\left(\sum_{k=1}^{d}\gamma^p_{e_k}Q^p_{k}\right)^p C^p\leq B^p \left(\sum_{k=1}^{d}\gamma_{e_k}Q_k\right)C^p
	\end{equation*}
for any $p\geq 1$. It is worth noting that the operator $\sum_{k=1}^{d}\gamma_{e_k}Q_{k}$ is a partial isometry, {\it i.e.,} 
\begin{equation*}
	\norm{\sum_{k=1}^{d}\gamma_{e_k}Q_k}\leq 1.
\end{equation*}
Therefore, $S_{1,p}\leq \norm{B}^p\norm{C}^p \leq (1-|c_{0}|^2)^p$.\\ 

For, $m\geq 2$, we have 
\begin{align*}
	S_{m,p} = \sum_{|\alpha|=m} \gamma^{p}_{\alpha}c^{p}_{\alpha} &
	= \sum_{|\alpha|=m} \gamma^{p}_{\alpha} \left(\sum_{\substack{w\in W(m,d)\\ \alpha(w)=\alpha}} B Q_{w(1)}D\cdots D Q_{w(k)}C\right)^{p}\\&
	\leq \left(\sum_{w\in W(m,d)}B Q_{w(1)}D\cdots D \gamma_{\alpha(w)}Q_{w(k)}C\right)^{p}\\& 
	=\left(\sum_{\nu \in W(m-1, d)} B Q_{\nu(1)}D \cdots Q_{\nu (m-1)} D
	\sum_{k=1}^{d}\gamma_{\alpha(\nu)+e_{k}}Q_{k}C \right)^{p} \\ &
	= \left(\sum_{\nu \in W(m-1, d)}B Q_{\nu(1)}D \cdots Q_{\nu (m-1)} D H_{\alpha(\nu)}C\right)^{p},
\end{align*}
where $H_{\alpha(\nu)}=\sum_{k=1}^{d}\gamma_{\alpha(\nu)+e_{k}}Q_{k}$ is a partial isometry.
We observe that $S_{m,p}$ can be expressed as the coefficient pairing of the homogeneous polynomials 
\begin{align*}
	B(Q(z)D)^{k-1}= &\sum_{\nu \in W(m-1, d)}B Q_{\nu(1)}D \cdots Q_{\nu (m-1)} Dz_{\nu(1)}\cdots z_{\nu(m-1)}\\[2mm] &
	\text{and}\,\, \sum_{|\alpha|=m-1} H_{\alpha}C z^{\alpha}.
\end{align*}
Using the orthonormality of the monomials on $\mathbb{T}^{d-1}$, the pairing can be realized by the integral:
\begin{equation*}
	S_{m,p}\leq \left(\int_{\mathbb{T}^{d-1}}B(Q(z)D)^{m-1}\sum_{|\alpha|=m-1}H_{\alpha}z^{-\alpha}C d\mu \right)^{p},
\end{equation*}
where $d\mu$ is normalized Lebesgue measure on the torus $\mathbb{T}^{d-1}$. By virtue of Cauchy-Schwarz inequality, we obtain
\begin{equation}\label{AMP-P1-e-004}
	S^{2}_{m,p}\leq \left[\int_{\mathbb{T}^{d-1}}\norm{B(Q(z)D)^{m-1}}^{2}d\mu \, \int_{\mathbb{T}^{d-1}}\norm{\sum_{|\alpha|=m-1}H_{\alpha}z^{-\alpha}C}^2 d\mu\right]^{p}.
\end{equation}
Since the monomials $z^{-\alpha}$ are orthonormal on the torus $\mathbb{T}^{d-1}$ and $H_{\alpha}$ is a partial isometry, \eqref{AMP-P1-e-004} gives
\begin{align*}
	S^2_{m,p}&\leq \left[\int_{\mathbb{T}^{d-1}}\norm{B}^2 d\mu \, \int_{\mathbb{T}^{d-1}} \sum_{|\alpha|=m-1}\norm{H_{\alpha}C}^{2}\right]^p\\[2mm] &
	\leq \norm{B}^{2p} \norm{C}^{2p}\left[\int_{\mathbb{T}^{d-1}}\left(\sum_{|\alpha|=m-1}1\right)\right]^{p}=\norm{B}^{2p} \norm{C}^{2p} \left\{\binom{d+m-2}{m-1}\right\}^p.
\end{align*}
Therefore, we obtain
\begin{equation*}
	S_{m,p} \leq \norm{B}^p \norm{C}^p \left\{\binom{d+m-2}{m-1}\right\}^{p/2}\leq (1-|c_{0}|^2)^{p}\left\{\binom{d+m-2}{m-1}\right\}^{p/2}
\end{equation*}
for any $1\leq p<\infty$ and $m\geq 1$. This completes the proof.
\end{pf}

	\begin{pf} [{\bf Proof of Theorem \ref{AMP-P1-thm-01}}]
	To prove Theorem \ref{AMP-P1-thm-01}, we need to estimate 
	\begin{align}\label{AMP-P1-e-005}
		\norm{f}_{p,r}=\sum_{m=0}^{\infty} S_{m,p} r^{mp} \nonumber &=|c_{0}|^p + \sum_{m=1}^{\infty} S_{m,p} r^{mp}\\  & \leq |c_{0}|^p + (1-|c_{0}|^2)^p\sum_{m=1}^{\infty} r^{mp} \left\{\binom{d+m-2}{m-1}\right\}^{p/2}.
	\end{align}
The right hand side of \eqref{AMP-P1-e-005} is at most $1$ for all $|c_{0}|\in [0,1]$ if, and only if, 
\begin{equation*}
	\sum_{m=1}^{\infty} r^{mp} \left\{\binom{d+m-2}{m-1}\right\}^{p/2}\leq \inf_{0<|c_{0}|<1} \frac{1-|c_{0}|^p}{(1-|c_{0}|^2)^p}.
\end{equation*}
Thus, if $r^*\in (0,1)$ is the root of 
\begin{equation*}
		\sum_{m=1}^{\infty} r^{mp} \left\{\binom{d+m-2}{m-1}\right\}^{p/2} = \inf_{x\in (0,1)}\frac{1-x^p}{(1-x^2)^p},
\end{equation*}
then $\norm{f}_{p, r}\leq 1$ for all $f\in \mathcal{A}_{d}$. Consequently, $r^*\leq K_{p}(\mathcal{A}_{d})$. This completes the proof.
	\end{pf}

\section{Upper bound for $p$-Bohr-Agler radius: Theorem \ref{AMP-P1-thm-02}}
	
The proof of Theorem \ref{AMP-P1-thm-02} is based on a construction essentially due to Maurizi and Queffélec \cite{Maurizi-Queffelec-2010}. Let $q,m$ be positive integers. Consider the $q\times q$ matrix
\begin{equation*}
	A_q=\big(\omega^{ij}\big)_{i,j=0,\ldots,q-1},
\end{equation*}
where
\begin{equation*}
	\omega=\exp\left(\frac{2\pi i}{q}\right).
\end{equation*}
We observe that the entries of $(A^*_{q}A_q)$ are
\begin{align*}
	\sum_{j=0}^{q-1}\overline{\omega}^{jk} \omega^{jl}=\sum_{j=0}^{q-1}\omega^{j(l-k)}= 
	\begin{cases}
		q & \text{if } k=l \\
		0  & \text{if } k\neq l.
	\end{cases}
\end{align*}
Therefore, we obtain $A^*_{q}A_q=qI$ and $\norm{A_q}=\sqrt{q}$ (using the operator norm).
We define $q$-tuples of variables $z^{(j)}=(z^{(j)}_{1}, \ldots,z^{(j)}_{q} )$ for $j=1, 2, \ldots, m$. Let $\Gamma (z_1, \dots, z_q)$ be the matrix with $z_1, \ldots, z_q$ on the diagonal. Now we define
\begin{equation}\label{AMP-P1-e-006}
	Q(z^{(1)}, \ldots,z^{(m)}):= e^t_{1}A_q\Gamma(z^{(1)})\cdots A_q\Gamma(z^{(m)})\mathbbm{1} 
\end{equation}
where $e_{1}=(1, \ldots, 0)^t$ and $\mathbbm{1}=(1, \ldots, 1)^t\in \mathbb{C}^{q}$. We denote the entries of $A_{q}$ by $A_{ij}$. Expanding $Q(z)$ explicitly we obtain 
\begin{align*}
	Q(z)&=\sum_{i_1, \ldots, i_m} A_{1i_{1}}z_{i_{1}}^{(1)}A_{i_{1}i_{2}}z_{i_{2}}^{(2)}\cdots A_{i_{m-1}i_{m}} z_{i_{m}}^{(m)}\\ &=\sum_{i_1, \ldots, i_m} A_{1i_{1}}A_{i_{1}i_{2}}\cdots A_{i_{m-1}i_{m}} z_{i_{1}}^{(1)}z_{i_{2}}^{(2)}\cdots z_{i_{m}}^{(m)}.
\end{align*}
Since every entry of $A_q$ has modulus one, each nonzero coefficient appearing in this expansion of $Q$ is unimodular. Moreover, there are exactly $q^m$ such coefficients. Consequently, the $\ell^p$-norm of the homogeneous polynomial $Q$ is the following:
\begin{equation*}
	\norm{Q}_{p}=\left(\sum_{i_1, \ldots, i_m}\norm{A_{1i_{1}}A_{i_{1}i_{2}}\cdots A_{i_{m-1}i_{m}}}^p\right)^{1/p}=q^{m/p}
\end{equation*}
	for any $1\leq p<\infty$. Recall the Agler norm of the homogeneous polynomial $Q$ is given by 
	\begin{equation*}
		\norm{Q}_{A}=\sup \{Q(T)\}
	\end{equation*}
where the supremum is taken over all $d$-tuples $T$ of commuting strictly contractive operators on a Hilbert space. In order to prove Theorem \ref{AMP-P1-thm-02}, we need the following lemma from \cite{knese-PAMS-2025}.

\begin{lem}\cite{knese-PAMS-2025}
	The polynomial $Q$ as defined in \eqref{AMP-P1-e-006} is homogeneous of degree $m$ and satisfies 
	\begin{equation*}
		\norm{Q}_{A}\leq q^{(m+1)/2}.
	\end{equation*}
\end{lem}
	
	\begin{pf}[{\bf Proof of Theorem \ref{AMP-P1-thm-02}}]
	To prove Theorem \ref{AMP-P1-thm-02}, we consider the homogeneous polynomial $Q$ constructed in \eqref{AMP-P1-e-006}. We want to estimate 
	\begin{equation}\label{AMP-P1-e-007}
		\frac{\norm{Q_{r}}_{p}}{\norm{Q}_{A}}\geq \frac{r^m q^{m/p}}{q^{(m+1)/2}}=r^m q^{\frac{2m-(m+1)p}{2p}}.
	\end{equation}
It is worth noting that, whenever the right-hand side of \eqref{AMP-P1-e-007} exceeds 1, we necessarily have $r> K_{p}(\mathcal{A}_{qm})$. It follows that 
\begin{equation*}
	r>q^{\frac{(m+1)p-2m}{2pm}} \quad \text{implies} \quad r>K_{p}(\mathcal{A}_{qm}).
\end{equation*}
Therefore, 
\begin{equation*}
	K_{p}(\mathcal{A}_{qm})\leq q^{\frac{1}{2m}+\frac{p-2}{2p}}.
\end{equation*}
Since $K_p(\mathcal{A}_d)$ is monotone decreasing in $d$ for every
$1\leq p<\infty$, we may choose
\begin{equation*}
	m=\lfloor\log d\rfloor,\qquad
	q=\left\lfloor\frac{d}{\log d}\right\rfloor.
\end{equation*}
With this choice, $qm\leq d$, and hence the monotonicity of
$K_p(\mathcal{A}_d)$ gives
\begin{equation*}
	K_p(\mathcal{A}_{qm})\geq K_p(\mathcal{A}_d).
\end{equation*}
This gives the desired estimate \eqref{AMP-P1-e-006-a}.
We observe that 
\begin{equation*}
	q^{\frac{1}{2}-\frac{1}{p}}\leq \left(\frac{d}{\log d}\right)^{\frac{1}{2}-\frac{1}{p}}=\left(\frac{\log d}{d}\right)^{\frac{2-p}{2p}}.
\end{equation*}
Since $q^{1/2m}=\exp \left((1/2m )\log q\right)$, we obtain the following estimate 
\begin{equation*}
	q^{\frac{1}{2}-\frac{1}{p}}\cdot q^{\frac{1}{2m}}\leq \left(\frac{\log d}{d}\right)^{\frac{2-p}{2p}} \exp \left(O\left(\frac{1}{\log d}\right)\right).
\end{equation*}
In view of \cite[Theorem 1.5]{das-2023}, we have 
\begin{equation*}
	K_p(\mathcal{S}_d)\sim \left(\frac{\log d}{d}\right)^{\frac{2-p}{2p}}
\end{equation*}
for any $p\in (1,2)$. Therefore, by virtue of $K_p(\mathcal{A}_d)\geq K_p(\mathcal{S}_d)$, we obtain
\begin{equation*}
	K_{p}(\mathcal{A}_{d})\sim \left(\frac{\log d}{d}\right)^{\frac{2-p}{2p}}
\end{equation*}
for any $p\in (1,2)$. This completes the proof.
	\end{pf}

\section{Upper bound for Dixon's constant: Theorem \ref{AMP-P1-thm-03}}

Dixon \cite{Dixon-JLMS-1976} has provided the bound for $C_m(d)$ that shows the correct growth with respect to $d$. Precisely, Dixon has proved that 
\begin{equation}\label{AMP-P1-e-008}
	C_m(d)\leq G_{\mathbb{C}} (3d)^{(m-2)/2}(2e)^m,
\end{equation}
where $G_{\mathbb{C}}\in [1.33807, 1.40491]$ is the complex Grothendieck constant (see \cite{Friedland-Lim-Zhang-2018}). Using the classical Bohnenblust-Hille inequality \cite{Bohnenblust-Hille-1931} and the polarization constants, Knese \cite{knese-PAMS-2025} has obtained improved bound of $C_m(d)$ in \eqref{AMP-P1-e-008}. Our main aim is to study the Dixon's inequality \eqref{AMP-P1-e-008} for any unit ball of $\ell^d_p$, $1\leq p<\infty$.\\

The proof of Theorem \ref{AMP-P1-thm-03} relies on two principal ingredients: Bohnenblust-Hille-type inequality and polarization constant for the unit ball of $\ell^d_p$. Firstly, the classical Bohnenblust-Hille inequality states that there is a (smallest) constant $H_{m, \infty}$ such that for any $d$ and any $m$-linear form $L: \mathbb{C}^d \times\cdots \times \mathbb{C}^d\rightarrow \mathbb{C}$, we have 
\begin{equation}\label{AMP-P1-e-009}
\left(\sum_{i_1,\ldots,i_m=1}^{d}|L(e_{i_1},\ldots, e_{i_m})|^{\frac{2m}{m+1}}\right)^{\frac{m+1}{2m}}\leq H_{m,\infty} \norm{L}_{\infty},
\end{equation}
where $\norm{L}_{\infty}= \sup \{|L(z_1, \ldots, z_m)|: z_j\in \mathbb{D}^d\,\, \mbox{for}\,\, j=1,2,\ldots,m\}$ and $e_{i}$ denotes the standard basis for $\mathbb{C}^d$. Moreover, the $\ell_{\frac{2m}{m+1}}$-norm on the left-hand side of the inequality \eqref{AMP-P1-e-009} is optimal. In other words, the inequality cannot hold with the $\ell_r$-norm replacing the $\ell_{\frac{2m}{m+1}}$-norm for any $r<\frac{2m}{m+1}$, with a constant independent of the number of variables. Several extensions and analogues of the Bohnenblust-Hille inequality preserves its core feature: the constant remains completely independent of the number of variables. These variants replace the $\ell^d_{\infty}$-sup norm on the right-hand side of \eqref{AMP-P1-e-009} with the general $\ell^d_p$-uniform norm, appropriately adjusting the summability exponent on the left-hand side. The following optimal Bohnenblust-Hille type inequality was due to Praciano-Pereira \cite{praciano-1981} and Dimant and Sevilla-Peris \cite{Dimant-2016}.

\begin{thm}\label{Theorem-Bohnenblust}
	Let $m\in \mathbb{N}$ and $m<p\leq \infty$. Consider the exponents 
	\begin{equation*}
		\frac{1}{\lambda}=1-\frac{m}{p} \quad \mbox{and} \quad \frac{1}{\mu} = \frac{1}{m}\left(\frac{1}{\lambda}+\frac{m-1}{2}\right)=\frac{m+1}{2m}-\frac{1}{p}.
	\end{equation*}
Then there exists a constant $H_{m,p}>0$ such that for every $m$-linear form $L$ of $d$ variables, we have 
\begin{enumerate}
	\item[(i)] If $p\leq 2m$, then 
	\begin{equation*}
		\left(\sum_{i_1, \ldots, i_m}^{d} |L(e_{i_1}, \ldots, e_{i_m})|^{\lambda}\right)^{1/\lambda}\leq H_{m,p} \sup_{\substack{\norm{z_{j}}\leq 1 \\ j=1,2,\ldots, m}} |L(z_1,\ldots,z_m)|.
	\end{equation*}  
\item[(ii)] If $2m<p$, then 
\begin{equation*}
	\left(\sum_{i_1, \ldots, i_m}^{d} |L(e_{i_1}, \ldots, e_{i_m})|^{\mu}\right)^{1/\mu}\leq H_{m,p} \sup_{\substack{\norm{z_{j}}\leq 1 \\ j=1,2,\ldots, m}} |L(z_1,\ldots,z_m)|.
\end{equation*}
\end{enumerate}
Moreover, the exponents $\lambda$ and $\mu$ are optimal.
\end{thm}
It is worth noting that in the limit case $(p=\infty)$, we can recover the classical Bohnenblust-Hille exponent $\frac{2m}{m+1}$. A very good reference for the history on the Bohnenblust-Hille inequalities is the monograph \cite{defant-book}.\\

An $m$-linear form $L: \mathbb{C}^d\times \cdots \times \mathbb{C}^d \rightarrow \mathbb{C}$ is said to be symmetric if 
\begin{equation*}
	L(z_1, \ldots, z_m)=L(z_{\sigma(1)}, \ldots, z_{\sigma(m)})
\end{equation*}
for any $z_1, \ldots, z_m \in \mathbb{C}^d$ and any permutation $\sigma$ on $\{1,2,\ldots,m\}$. Now, we discuss the polarization constant. The polarization inequality states that there is a constant $\text{Pol}_{m,p}$ such that for any $1\leq p\leq \infty$ and $d\in \mathbb{N}$, we have 
\begin{equation*}
	\norm{L}_{p}\leq  \text{Pol}_{m,p} \sup \{|L(z,\ldots,z)|: z\in \ell^d_p\}
\end{equation*}
for any symmetric $m$-linear form $L: \mathbb{C}^d\times \cdots \times \mathbb{C}^d \rightarrow \mathbb{C}$.\\

A mapping $Q: \mathbb{C}^d \rightarrow \mathbb{C}$ is said to be an $m$-homogeneous polynomial of degree $m$ if there exists a symmetric $m$-linear form $\hat{L}: \mathbb{C}^d\times \cdots \times \mathbb{C}^d \rightarrow \mathbb{C}$ such that 
\begin{equation*}
	Q(z)=\hat{L}(z,\ldots,z).
\end{equation*}
Using the standard multi-index notation, we write an $m$-homogeneous polynomial $Q\in \mathbb{C}[z_1,\ldots,z_d]$ as 
\begin{equation*}
	Q(z)=\sum_{\alpha: |\alpha|=m} Q_{\alpha}z^{\alpha}.
\end{equation*} 
Further, we can express the homogeneous polynomials in terms of the ``words'' formula used above as
\begin{equation*}
	Q(z)=\sum_{w\in W(m,d)} \frac{Q_{\alpha(w)}}{\binom{m}{\alpha(w)}}z_{w},
\end{equation*}
where $z_w=z_{w(1)}\cdots z_{w(m)}$. Then, 
\begin{equation*}
	\hat{L}(Q)(z^{(1)},\ldots,z^{(m)}):=\sum_{w\in W(m,d)}\frac{Q_{\alpha(w)}}{\binom{m}{\alpha(w)}} z^{(1)}_{w(1)}\cdots z^{(m)}_{w(m)}
\end{equation*}
is a symmetric $m$-linear form with 
\begin{equation*}
	\hat{L}(Q)(z,\ldots,z)=Q(z).
\end{equation*}
In 1986, Sarantopoulos \cite{Sarantopoulos-1986} obtained a bound for $\text{Pol}_{m,p}$. Also, we refer a theorem by Harris \cite{Harris-1975}, which provides the bound for $\text{Pol}_{m,\infty}$.

\begin{thm}\cite{Sarantopoulos-1986}\label{Theorem-Sarantopoulos}
	For $1\leq p\leq m'$, we have 
	\begin{equation*}
		\text{Pol}_{m,p}=\frac{m^{m/p}}{m!}.
	\end{equation*}
Further, for $p>m$
\begin{equation*}
	\text{Pol}_{m,p}\leq \frac{m^{m/p'}}{m!},
\end{equation*}
where $p'$ is the conjugate exponent of $p$.
\end{thm}

Next, we require a dual version of the Bohnenblust-Hille type inequality. The projective tensor norm on the space of $m$-linear form defined on $\ell^d_p$
 is given by 
 \begin{equation*}
 	\norm{L}_{V,p}:= \inf \left\{\sum_{r=1}^{N}|\eta_r|\right\}.
 \end{equation*}
Here the infimum is taken over all possible representations of 
\begin{equation*}
	L= \sum_{r=1}^{N} \eta_r\, g_r^{(1)}\otimes\cdots \otimes g_r^{(m)},
\end{equation*}
where every $g_r^{(j)}: \mathbb{C}^d\rightarrow \mathbb{C}$ is a linear functional with 
\begin{equation*}
	\norm{g_r^{(j)}}_{p}=\sup_{z\in \ell^d_{p}}|g_r^{(j)}(z)|\leq 1
\end{equation*}
and 
\begin{equation*}
	(g_r^{(1)}\otimes\cdots \otimes g_r^{(m)}) (z_1, \ldots, z_m)=g_r^{(1)}(z_1)\cdots g_r^{(m)}(z_m).
\end{equation*}
Let $e(w)= e(w(1)) \otimes \cdots \otimes e(w(m))$ and $L_w=L(e(w))$. Then, we can write the $m$-linear form as $L=\sum_{w\in W(m,d)} L_w e(w)$. The dual norm of $L$ is defined by 
\begin{equation*}
	\norm{L}_{V,p}=\sup \left\{\bigg|\sum_{w\in W(m,d)}L_w K_w\bigg|\right\},
\end{equation*}
where the supremum is taken over all $m$-linear form $K=\sum_{w\in W(m,d)} K_w e(w)$ such that $\norm{K}_p=\sup_{z\in B_{\ell^d_p}} |K(z)|\leq 1$.
In view of Theorem \ref{Theorem-Bohnenblust}, the Bohnenblust-Hille type inequalities imply that for such $m$-linear form $K$, we have
\begin{equation*}
	\left(\sum_{w\in W(m,d)}|K_w|^{\frac{p}{p-m}}\right)^{\frac{p-m}{p}} \leq H_{m,p} \quad \quad \mbox{for} \,\,\, m\leq p\leq 2m
\end{equation*}
and 
\begin{equation*}
	\left(\sum_{w\in W(m,d)}|K_w|^{\frac{2mp}{mp+p-2m}}\right)^{\frac{mp+p-2m}{2mp}}\leq H_{m,p} \quad \quad \mbox{for} \,\,\, p>2m.
\end{equation*}
By using H\"{o}lder's inequality and the fact that the cardinality of the set $W(m,d)=d^m$, we have the following: 
For $m\leq p\leq 2m$,
\begin{equation*}
	\norm{L}_{V,p}\leq \left(\sum_{w\in W(m,d)}|K_w|^{\frac{p}{p-m}}\right)^{\frac{p-m}{p}}\left(\sum_{w\in W(m,d)}|L_w|^{\frac{p}{m}}\right)^{\frac{m}{p}} \leq H_{m,p}\, d^{\frac{m^2}{p}}\,\sup_{w\in W(m,d)}|L_w|.
\end{equation*}
For $p>2m$, 
\begin{align*}
	\norm{L}_{V,p}&\leq \left(\sum_{w\in W(m,d)}|K_w|^{\frac{2mp}{mp+p-2m}}\right)^{\frac{mp+p-2m}{2mp}} \left(\sum_{w\in W(m,d)}|L_w|^{\frac{2mp}{2m+mp-p}}\right)^{\frac{2m+mp-p}{2mp}}\\[3mm]
	& \leq H_{m,p} \, d^{\frac{2m+mp-p}{2p}}\, \sup_{w\in W(m,d)} |L_w|.
\end{align*}

We are now ready to give the proof of Theorem \ref{AMP-P1-thm-03} concerning Dixon's generalized bound for $C_{m,p}$.

\begin{pf}[{\bf Proof of Theorem \ref{AMP-P1-thm-03}}]
Let $Q\in \mathbb{C}[z_1,\ldots,z_d]$ be an $m$-homogeneous polynomial and $T$ be a $d$-tuple of strictly commuting contractive operators on a Hilbert space $\mathcal{H}$. Let $u, v\in \mathcal{H}$ be unit vectors such that $\norm{u}=\norm{v}=1$. As demonstrated above, we write the $m$-homogeneous polynomial $Q(z)=\sum_{\alpha: |\alpha|=m}Q_{\alpha}z^{\alpha}$ in symmetric word formula as
\begin{equation*}
	Q(z)=\sum_{w\in W(m,d)}L_{w}z_{w},
\end{equation*} 
where $L_{w}=\frac{Q_{\alpha(w)}}{\binom{m}{\alpha(w)}}$. We set the $m$-linear form $L=\hat{L}(Q)$. Then, we obtain 
\begin{equation}\label{AMP-P1-e-010}
	\innpdct{Q(T)u, v}=\sum_{w\in W(m,d)} L_w \innpdct{T_{w}u, v}.
\end{equation} 
If we separate the ``word'' $w$ into $\gamma \in W(m-1,d)$ and $k\in [d]$, then \eqref{AMP-P1-e-010} becomes 
\begin{equation}\label{AMP-P1-e-011}
	\innpdct{Q(T)u, v}= \sum_{\substack{\gamma\in W(m-1, d)\\ k\in [d]}}L_{\gamma,k}\innpdct{T_{\gamma}u, T^*_{k}v}.
\end{equation}
In view of Grothendieck's inequality (see \cite{Friedland-Lim-Zhang-2018}), \eqref{AMP-P1-e-011} is bounded by 
\begin{equation*}
	G_{\mathbb{C}}\, \sup \left\{\left|\sum_{\substack{\gamma\in W(m-1, d)\\ k\in [d]}}L_{\gamma, k}F_{\gamma}x_k\right|: |F_{\gamma}|, |x_k|\leq 1 \,\, \mbox{for all}\,\, \gamma \in W(m-1,d) ,k\in [d]\right\},
\end{equation*}
where $G_{\mathbb{C}}$ is the complex Grothendieck constant. For $(m-1)$-linear form $F=\sum_{\gamma \in W(m-1, d)}F_{\gamma}e(\gamma)$ with $|F_{\gamma}|\leq 1$, we have
\begin{equation*}
	\norm{F}_{V,p} = \begin{cases}
		H_{m-1,p}\, d^{\frac{(m-1)^2}{p}} & \text{whenever }\,\, (m-1)\leq p\leq 2(m-1) \\[3mm]
		H_{m-1,p}\, d^{\frac{(m-1)(p+2)-p}{2p}} & \text{whenever}\,\, p>2(m-1).
	\end{cases}
\end{equation*}
Given such $F$ and for any $\epsilon >0$, we can represent 
\begin{equation*}
	F=\sum_{r=1}^{N}\eta_r\, g_r^{(1)}\otimes \cdots \otimes g_r^{(m-1)}
\end{equation*}
satisfying $\sum_{r=1}^{N}|\eta_r|\leq \norm{F}_{V,p}+\epsilon$ and $\norm{g_r^{(j)}}_{p}\leq 1$. \\

Since the pairing of the coefficients of $L$ with those of simple tensors whose coefficients are bounded by $1$ corresponds to evaluating $L$ on $(\ell^d_p)^m$, it follows that
\begin{align*}
	\left|\sum_{\substack{\gamma\in W(m-1, d)\\ k\in [d]}} L_{\gamma,k} F_{\gamma} x_k\right| &\leq \left|\sum_{\gamma, k}L_{\gamma, k} \left(\sum_{r=1}^{N}\eta_r (g_r^{(1)}\otimes \cdots \otimes g_r^{(m)})x_k\right)\right|\\
	& \leq \sum_{r=1}^{N} |\eta_r| \norm{L}_{p}\\
	& \leq \left(\norm{F}_{V,p}+\epsilon\right)\norm{L}_p.
\end{align*}
Letting $\epsilon \rightarrow 0$, we have
\begin{equation*}
	\innpdct{Q(T)u, v}\leq G_{\mathbb{C}} \norm{F}_{V,p} \norm{\hat{L}(Q)}_{p}
\end{equation*}
for all $u, v\in \mathcal{H}$. Using the polarization constants, finally we obtain
\begin{equation*}
\norm{Q}_{A} = \begin{cases}
		G_{\mathbb{C}}\,H_{m-1,p}\, d^{\frac{(m-1)^2}{p}}\,\text{Pol}_{m,p}\norm{Q}_{p} & \text{if }\,\, (m-1)\leq p\leq 2(m-1) \\[3mm]
		G_{\mathbb{C}}\,H_{m-1,p}\, d^{\frac{(m-1)(p+2)-p}{2p}}\,\text{Pol}_{m,p}\norm{Q}_p & \text{if}\,\, p>2(m-1).
	\end{cases}
\end{equation*}
Therefore, 
\begin{equation*}
C_{m,p}(d) \leq \begin{cases}
	G_{\mathbb{C}}\,H_{m-1,p}\, d^{\frac{(m-1)^2}{p}}\,\text{Pol}_{m,p} & \text{if }\,\, (m-1)\leq p\leq 2(m-1) \\[3mm]
	G_{\mathbb{C}}\,H_{m-1,p}\, d^{\frac{(m-1)(p+2)-p}{2p}}\,\text{Pol}_{m,p} & \text{if}\,\, p>2(m-1).
\end{cases}
\end{equation*}
By virtue of Theorem \ref{Theorem-Sarantopoulos}, we obtain the desired estimate for $C_{m,p}(d)$. This completes the proof.
\end{pf}
\section{The $p$-Bohr Radius for the Annulus}
In this section, we study the $p$-Bohr radius for the annulus and establish its relation with the known $p$-Bohr radius for the bidisk.
Let $0 < r < R$ and consider the open annulus 
\[
A_{R,r} \coloneqq \{z \in \mathbb{C} : r < |z| < R\}.
\]
Each function $f \in H^{\infty}(A_{R,r})$ admits a unique Laurent series expansion
\[
f(z) = \sum_{k=-\infty}^{\infty} a_k z^k.
\]
Following \cite{Baran-Wojtylak-JFA-2026}, for each $p \geq 1$ and $\rho > 0$, we define the $\ell^p$-norm of the series coefficients by
\begin{equation}\label{eq:lp_norm_annulus}
	\|f\|_{\hat{L}^p, \rho} := \left( \sum_{k \ge 0} |a_k|^p R^{kp} \rho^{kp} + \sum_{k < 0} |a_k|^p r^{kp} \rho^{-kp} \right)^{1/p}.
\end{equation}

\begin{defn}[$p$-Bohr radii for the annulus]
	Let $p \geq 1$. The \emph{$p$-Bohr radius} of the annulus $A_{R,r}$ is defined by
	\begin{equation*}
		K_p(A_{R,r}) \coloneqq \sup \left\{ \rho > 0 : \|f\|_{\hat{L}^p, \rho} \le 1 \quad \forall f \in H^{\infty}(A_{R,r}) \text{ with } \sup_{z \in A_{R,r}} |f(z)| \le 1 \right\}.
	\end{equation*}
	The corresponding \emph{$p$-Bohr radius} associated with the Schur-Agler class on the annulus is defined by
	\begin{equation*}
		K_p(\mathcal{T}_{A_{R,r}}) \coloneqq \sup \left\{ \rho > 0 : \|f\|_{\hat{L}^p, \rho} \le 1 \quad \forall f \in H^{\infty}(A_{R,r}) \text{ with } \|f\|_{\mathcal{T}_{A_{R,r}}^{\circ}} \le 1 \right\},
	\end{equation*}
	where $\norm{f}_{\mathcal{T}_{A_{R,r}}^{\circ}}$ denotes the Agler norm of $f\in H^{\infty}(\mathbb{D}^d)$ with respect to the set of $d$-tuples of strictly contractive operators on some Hilbert space..
	
\end{defn}

On the unit bidisk $\mathbb{D}^2$, let $g(w) = \sum_{\alpha} c_{\alpha} w^{\alpha} \in H^{\infty}(\mathbb{D}^2)$, where $w = (w_1, w_2)$ and $\alpha = (\alpha_1, \alpha_2)$. For $\rho > 0$, write
\begin{equation*}
	\|g_{\rho}\|_{\hat{L}^p} \coloneqq \left( \sum_{\alpha} |c_{\alpha}|^p \rho^{|\alpha| p} \right)^{1/p}, \quad |\alpha| = \alpha_1 + \alpha_2.
\end{equation*}
Recall, the $p$-Bohr radius on the bidisk $\mathbb{D}^2$ is given by
\begin{equation*}
	K_{p}(\mathcal{S}_2) \coloneqq \sup \left\{ \rho > 0 : \|g_{\rho}\|_{\hat{L}^p} \le 1 \quad \mbox{for all}\,\, g \in H^{\infty}(\mathbb{D}^2) \text{ with } \sup_{w \in \mathbb{D}^2} |g(w)| \le 1 \right\}.
\end{equation*}
Let $\mathcal{R}(A_{R,r})$ be the algebra of all rational functions on the annulus $A_{R,r}$. In view of \cite[Lemma 6.1]{Baran-Wojtylak-JFA-2026}, we have the analogous observation for $p$-Bohr radius.

\begin{lem}\label{Lemma-Rational}
	Let $p \ge 1$ and $0 < r < R$. Then
	\begin{equation*}
		K_p(\mathcal{T}_{A_{R,r}}) = \sup \left\{ \rho > 0 : \|f\|_{\hat{L}^p, \rho} \le 1 \quad \forall f \in \mathcal{R}(A_{R,r}) \text{ with } \|f\|_{\mathcal{T}_{A_{R,r}}} \le 1 \right\}.
	\end{equation*}
\end{lem}
Now we want to establish a lower bound for $K_p(\mathcal{T}_{A_{R,r}})$.

\begin{thm}
	Let $p \geq 1$. If
	\begin{equation*}
		\frac{r}{R} \le (K_{p}(\mathcal{S}_2))^2,
	\end{equation*}
	then
	\begin{equation*}
		K_p(\mathcal{T}_{A_{R,r}}) \geq K_{p}(\mathcal{S}_2).
	\end{equation*}
\end{thm}

\begin{pf}
	Fix an arbitrary rational function $f(z) = \sum_{k=-\infty}^{\infty} a_k z^k \in \mathcal{R}(A_{R,r})$ satisfying
	\begin{equation*}
		\norm{f}_{\mathcal{T}_{A_{R,r}}} < 1
	\end{equation*}
	and $\rho< K_p(\mathcal{S}_{2})$. By virtue of Lemma \ref{Lemma-Rational}, it suffices to work with $\mathcal{R}(A_{R,r})$. In view of \cite[Theorem 2.6]{Baran-Wojtylak-JFA-2026} and And\^{o}'s inequality, there exists a rational function $g \in \mathcal{R}(\overline{\mathbb{D}^2})$ with power series expansion $g(w) = \sum_{\alpha} c_{\alpha} w^{\alpha}$, such that
	\[
	f(z) = (g \circ \gamma)(z) = g\left( \frac{z}{R}, \frac{r}{z} \right), \quad \text{and} \quad \sup_{w \in \mathbb{D}^2} |g(w)| = \|g\|_{\mathcal{T}_{\mathbb{D}^2}} < 1,
	\]
	where $\gamma(z) = \left( \frac{z}{R}, \frac{r}{z} \right)$. Expanding $g\left( \frac{z}{R}, \frac{r}{z} \right)$ yields
	\[
	f(z) = \sum_{\alpha \in \mathbb{N}^2} c_{\alpha} \left( \frac{z}{R} \right)^{\alpha_1} \left( \frac{r}{z} \right)^{\alpha_2} = \sum_{\alpha \in \mathbb{N}^2} c_{\alpha} R^{-\alpha_1} r^{\alpha_2} z^{\alpha_1 - \alpha_2}.
	\]
	Comparing coefficients with the Laurent expansion of $f(z)$, we obtain
	\begin{equation}\label{eq:coeff_rel}
		a_k = \sum_{\substack{\alpha \in \mathbb{N}^2 \\ \alpha_1 - \alpha_2 = k}} c_{\alpha} \frac{r^{\alpha_2}}{R^{\alpha_1}}, \quad k \in \mathbb{Z}.
	\end{equation}
	
	Now let $\rho > 0$. We decompose $\|f\|_{\hat{L}^p, \rho}^p$ into its positive and negative index parts:
	\[
	\|f\|_{\hat{L}^p, \rho}^p = S_+ + S_-,
	\]
	where
	\[
	S_+ := \sum_{k \ge 0} |a_k|^p R^{kp} \rho^{kp}, \qquad S_- := \sum_{k < 0} |a_k|^p r^{kp} \rho^{-kp}.
	\]
	For $k \ge 0$, using identity \eqref{eq:coeff_rel} and the fact that $\alpha_1 - \alpha_2 = k$,
	\[
	|a_k| R^k \rho^k \le \sum_{\alpha_1 - \alpha_2 = k} |c_{\alpha}| \frac{r^{\alpha_2}}{R^{\alpha_1}} R^{\alpha_1 - \alpha_2} \rho^{\alpha_1 - \alpha_2} = \sum_{\alpha_1 - \alpha_2 = k} |c_{\alpha}| \left( \frac{r}{R\rho} \right)^{\alpha_2} \rho^{\alpha_1}.
	\]
	Similarly, for $k < 0$, since $\alpha_2 - \alpha_1 = -k > 0$,
	\[
	|a_k| r^k \rho^{-k} \le \sum_{\alpha_1 - \alpha_2 = k} |c_{\alpha}| \frac{r^{\alpha_2}}{R^{\alpha_1}} r^{\alpha_1 - \alpha_2} \rho^{-(\alpha_1 - \alpha_2)} = \sum_{\alpha_1 - \alpha_2 = k} |c_{\alpha}| \left( \frac{r}{R\rho} \right)^{\alpha_1} \rho^{\alpha_2}.
	\]
	Set
	\[
	s := \max\left( \rho, \frac{r}{R\rho} \right).
	\]
	For any $\alpha = (\alpha_1, \alpha_2) \in \mathbb{N}_{0}^2$, we observe that
	\[
	\left( \frac{r}{R\rho} \right)^{\min(\alpha_1, \alpha_2)} \rho^{\max(\alpha_1, \alpha_2)} \le s^{\alpha_1 + \alpha_2} = s^{|\alpha|}.
	\]
	Hence, applying the triangle inequality in $\ell^p$ to each disjoint diagonal fiber $\Lambda_k := \{\alpha \in \mathbb{N}_{0}^2 : \alpha_1 - \alpha_2 = k\}$,
	\[
	S_+ = \sum_{k \ge 0} |a_k R^k \rho^k|^p \le \sum_{k \ge 0} \left( \sum_{\alpha \in \Lambda_k} |c_{\alpha}| s^{|\alpha|} \right)^p,
	\]
	and
	\[
	S_- = \sum_{k < 0} |a_k r^k \rho^{-k}|^p \le \sum_{k < 0} \left( \sum_{\alpha \in \Lambda_k} |c_{\alpha}| s^{|\alpha|} \right)^p.
	\]
	By the standard sequence space embedding $\ell^1 \hookrightarrow \ell^p$ (namely, $\sum_j |x_j|^p \le (\sum_j |x_j|)^p$ for non-negative terms), or alternatively by decomposing across indices, we obtain
	\[
	\|f\|_{\hat{L}^p, \rho} \le \|f\|_{\hat{L}^1, \rho} \le \sum_{\alpha \in \mathbb{N}_{0}^2} |c_{\alpha}| s^{|\alpha|}.
	\]
	Furthermore, $\ell^p$-norm bound on the bidisk yields,
	\[
	S_+ + S_- \le \sum_{\alpha \in \mathbb{N}_{0}^2} |c_{\alpha}|^p s^{|\alpha| p} = \|g_s\|_{\hat{L}^p}^p.
	\]
	Since $r/R < (K_{p}(\mathcal{S}_2))^2$, the open interval $\left( \frac{r}{R K_{p}(\mathcal{S}_2)}, K_{p}(\mathcal{S}_2) \right)$ is non-empty. For every $\rho \in \left( \frac{r}{R K_{p}(\mathcal{S}_2)}, K_{p}(\mathcal{S}_2) \right)$, we have
	\[
	s = \max\left(\rho, \frac{r}{R\rho}\right) < K_{p}(\mathcal{S}_2).
	\]
	Since $\sup_{w \in \mathbb{D}^2} |g(w)| \le 1$ and $s < K_{p}(\mathcal{S}_2)$, the definition of the $p$-Bohr radius $K_{p}(\mathcal{S}_2)$ ensures that
	\[
	\|g_s\|_{\hat{L}^p}^p = \sum_{\alpha \in \mathbb{N}_{0}^2} |c_{\alpha}|^p s^{|\alpha| p} \le 1.
	\]
	Consequently, $\|f\|_{\hat{L}^p, \rho} \le 1$. Taking the supremum over all admissible $\rho$ yields
	\[
	K_p(\mathcal{T}_{A_{R,r}}) \ge K_{p}(\mathcal{S}_2),
	\]
	which completes the proof.
\end{pf}

	\vspace{3mm}
	
	\noindent\textbf{Compliance of Ethical Standards:}\\
	
	\noindent\textbf{Conflict of interest.} The authors declare that there is no conflict  of interest regarding the publication of this paper.
	\vspace{1.5mm}
	
	\noindent\textbf{Data availability statement.}  Data sharing is not applicable to this article as no datasets were generated or analyzed during the current study.
	\vspace{1.5mm}
	
	\noindent\textbf{Authors contributions.} All the authors have made equal contributions in reading, writing, and preparing the manuscript.\\
	
	\noindent\textbf{Acknowledgment:} 
	The research of the first named author is supported by research grant of NBHM, DAE, Govt. of India (No. 02011/19/2025/NBHM (R.P.)/R\&D II/9461).  The research of the second named author is supported by ANRF-MATRICS Research Grant, Govt. of India (ANRF/ARGM/2025/000750/MTR). The research of the third named author was supported by the research grant under DST-INSPIRE Faculty Fellowship (DST/INSPIRE/04/2019/001914) of Dr.
	Ramesh Manna during the initial preparation of the manuscript at NISER Bhubaneswar and the third named author is presently supported by the Institute Postdoctoral Fellowship at IIT Kanpur.


\begin{thebibliography}{99}
		
		
		
		
		
		
		
		
		
		
		
		\bibitem{agler-OTAA-1990} {\sc J. Agler}, On the representation of certain holomorphic functions defined on a polydisc, {\it Topics in operator theory: Ernst D. Hellinger memorial volume, Oper. Theory Adv. Appl.}, {\bf 48}, Birkh\"{a}user, Basel, 1990, 47--66.
		
		\bibitem{agler-McCarthy-1999} {\sc J. Agler} and {\sc J. E. McCarthy}, Nevalinna-Pick interpolation on the bidisk, {\it J. Reine Angew. Math.} {\bf 506} (1999), 191--204.
		
		\bibitem{agler-McCarthy-interpolation-book} {\sc J. Agler} and {\sc J. E. McCarthy}, {\it Pick interpolation and Hilbert function spaces}, Graduate Studies in Mathematics, {\bf 44}, American Mathematical Society, Providence, RI, 2002.		
		
		
		
		
		
		
		
		
		
		
		
		
		
		
		
		
		
			\bibitem{Subhadip-Vasu-P4-forum} {\sc V. Allu, H. Halder,} and {\sc S. Pal}, Arithmetic Bohr radius for the Minkowski space, {\it Forum Math.} {\bf 37} (2025), 987--995.
		
		\bibitem{Subhadip-Vasu-P5} {\sc V. Allu} and {\sc S. Pal}, On multidimensional Bohr radii for Banach spaces, {\it J. Operator Theory} {\bf 95} (2026), 101--123. DOI: 10.7900/jot.2024jul01.2498.
		
		
		
		
		
		
		
		
		
		
		
		
		
		
		
		
		
		
		\bibitem{Anderson-Dritschel-Rovnyak-2008}
	{\sc J. M. Anderson, M. A. Dritschel} and {\sc J. Rovnyak},
		Schwarz-Pick inequalities for the Schur-Agler class on the polydisk and unit ball,
		\textit{Comput. Methods Funct. Theory} \textbf{8} (2008), no. 1--2, 339--361.
		
		
		
		\bibitem{Ando-1963}
		{\sc T. And\^{o}},
		On a pair of commutative contractions,
		\textit{Acta Sci. Math. (Szeged)} \textbf{24} (1963), 88--90.
		
		
		\bibitem{Baran-Wojtylak-JFA-2026} {\sc R. Baran, P. Pikul, H. J. Woerdeman} and {\sc M. Wojtylak}, Contractive realization theory for the annulus and other intersections of disks on the Riemann sphere, {\it J. Funct. Anal.} {\bf 290} (2026), 111346.
		
		\bibitem{bayart-advance-2014} {\sc F. Bayart, D. Pellegrino}, and {\sc J. B. Seoane-Sep$\rm \acute{U}$lveda}, The Bohr radius of the $n$-dimensional polydisk is equivalent to $\sqrt{(log \, n)/n}$, {\it Adv. Math.} {\bf 264} (2014), 726--746.
		
		
		
		
		
		
		
		\bibitem{Blasco-Collect-2017} {\sc O. Blasco}, The $p$-Bohr radius of a Banach space, {\it Collect. Math.} {\bf 68} (2017), 87--100.
		
		
		\bibitem{boas-1997} {\sc H.P. Boas} and {\sc D. Khavinson}, Bohr's power series theorem in several variables, {\it Proc. Amer. Math. Soc.}  {\bf 125} (1997), 2975--2979.
		
		\bibitem{boas-2000} {\sc H.P. Boas}, Majorant Series,  {\it J. Korean Math. Soc.}  {\bf 37} (2000), 321--337.
		
		\bibitem{Bohnenblust-Hille-1931}
		{\sc H. F. Bohnenblust} and {\sc E. Hille},
		On the absolute convergence of Dirichlet series,
		\textit{Ann. of Math.} \textbf{32} (1931), no. 3, 600--622.
		doi:10.2307/1968255.
		
		\bibitem{Bohr-1914} {\sc H. Bohr}, A theorem concerning power series,  {\it Proc. Lond. Math. Soc.} s2-13 (1914), 1--5.
		
		
		
		
		
		
		
		
		\bibitem{das-2023} {\sc N. Das}, Estimates for generalized Bohr radii in one and higher dimensions, {\it Canad. Math. Bull.} {\bf 66} (2023), 682--699.
		
		\bibitem{Das-2024-forum} {\sc N. Das}, The $p$-Bohr radius for vector-valued holomorphic and pluriharmonic functions, {\it Forum Math.} {\bf 36} (2024), 765--782.
		
		\bibitem{Debnath-Sarkar-2021}
	{\sc 	R. Debnath} and {\sc J. Sarkar},
		Factorizations of Schur functions,
		\textit{Complex Anal. Oper. Theory} \textbf{15} (2021), no. 3, Paper No. 49, 31.
		
		
		
		\bibitem{defant-2006} {\sc A. Defant} and {\sc L. Frerick}, A logarithmic lower bound for multi-dimenional Bohr radii, {\it Israel J. Math.} {\bf 152} (2006), 17--28.
		
		
		
			\bibitem{defant-2011} {\sc A. Defant, L. Frerick, J. Ortega-Cerd${\rm \grave{A}}$, M. Ouna{\"i}es}, and {\sc K. Seip}, The Bohnenblust-Hille inequality for homogeneous polynomils in hypercontractive, {\it Ann. of Math.} {\bf 174} (2011), 512--517.
		
			\bibitem{defant-book} {\sc A. Defant, D. García,  M. Maestre}, and {\sc P. Sevilla-Peris}, \textit{Dirichlet Series and Holomorphic Functions in High Dimensions} (New Mathematical Monographs) Cambridge: Cambridge University Press, (2019) doi:10.1017/9781108691611.
			
			\bibitem{Defant-Prengel-2006} {\sc A. Defant} and {\sc C. Prengel}, Harald Bohr meets Stefan Banach, \textit{in: Methods in Banach Space Theory, in: London Math. Soc. Lecture Note Ser.} \textbf{337}, Cambridge University Press, Cambridge (2006), 317--339.
			
			\bibitem{Dimant-2016} {\sc V. Dimant} and {\sc P. Sevilla-Peris}, Summation of coefficients of polynomials on $\ell_p$ spaces, \textit{Publ. Mat.} \textbf{60} (2016), 289--310.
			
		\bibitem{Dixon-JLMS-1976} {\sc P. G. Dixon}, The von Neumann inequality for polynomials of degree greater than two, \textit{J. Lond. Math. Soc.} \textbf{14} (1976), 369--375.
		
		
		\bibitem{Djakov & Ramanujan & J. Anal & 2000} {\sc P. B. Djakov} and {\sc M. S. Ramanujan}, A remark on Bohr's theorem and its generalizations, \textit{J. Anal.} \textbf{8} (2000), 65--77.
		
		\bibitem{Dineen-Timoney-1989} {\sc S. Dineen} and {\sc R. M. Timoney}, Absolute bases, tensor products and a theorem of Bohr, \textit{Studia Math.} \textbf{94} (1989), 227--234.
		
		
		
		
		
		
		
		
		\bibitem{Friedland-Lim-Zhang-2018}
		{\sc S. Friedland, L.-H. Lim} and {\sc J. Zhang}, An elementary and unified proof of Grothendieck's inequality, \textit{Enseign. Math.} \textbf{64} (2018), 327--351.
		
		
		
		
		
		
		
		
		
		
		
		
		
		
		\bibitem{Harris-1975} {\sc L. A. Harris}, Bounds on the derivatives of holomorphic functions of vectors,
		in \textit{Analyse fonctionnelle et applications},
		Actualit\'es Sci. Indust., No. 1367,
		Hermann, Paris, 1975, 145--163.
		
		
		
		
		
		
		
		
		
		
		
		
		
		
		
		
		
		
		
		\bibitem{knese-PAMS-2025} {\sc G. Knese}, Three radii associated to Schur functions on the polydisk, {\it Proc. Amer. Math. Soc. Ser. B} {\bf 12} (2025), 48--63.
		
		\bibitem{Kojin-2024}
		{\sc K. Kojin},
		Some relations between Schwarz-Pick inequality and von Neumann's inequality,
		\textit{Complex Anal. Oper. Theory} \textbf{18} (2024), no. 4,
		Paper No. 95, 16.
		
		
		
		
		
		
		
		
		
		
		
		
		
		
		
		
		
		\bibitem{Maurizi-Queffelec-2010}
		{\sc B. Maurizi} and {\sc H. Queff\'{e}lec},
		Some remarks on the algebra of bounded Dirichlet series,
		\textit{J. Fourier Anal. Appl.} \textbf{16} (2010), no. 5, 676--692.
		doi:10.1007/s00041-009-9112-y.
		
		
		
		
		\bibitem{praciano-1981} {\sc T. Praciano-Pereira}, On bounded multilinear forms on a class of $\ell_p$ spaces, \textit{J. Math. Anal. Appl.} \textbf{81} (1981), 561--568. 
		
		
		
		
		
		
		
		
		
		
		
		
		
		\bibitem{Sarantopoulos-1986} {\sc I. Sarantopoulos}, Estimates for polynomial norms on $L^p(\mu)$ spaces, {\it Math. Proc. Cambridge Philos. Soc.} {\bf 99} (1986), 263--271.
		
		
		
		
		
		
		
		
		
		
		
		
		\bibitem{von-Neumann-1951}
		{\sc J. von Neumann},
		Eine Spektraltheorie f\"ur allgemeine Operatoren eines unit\"aren Raumes,
		\textit{Math. Nachr.} \textbf{4} (1951), 258--281.
		
		\bibitem{Varopoulos-1974}
		{\sc N. Th. Varopoulos},
		On an inequality of von Neumann and an application of the metric
		theory of tensor products to operators theory,
		\textit{J. Functional Analysis} \textbf{16} (1974), 83--100.

		
		
		
		
		
	\end{thebibliography}
\end{document}